\documentclass[11pt,a4paper,twoside]{amsart}
\usepackage[T1]{fontenc}
\usepackage[british]{babel}
\usepackage{lmodern}
\usepackage{amsmath,amssymb,amsthm}
\usepackage[expansion=false]{microtype}
\usepackage{booktabs}
\usepackage{tikz-cd}
\usepackage{xcolor}
\usepackage[hidelinks]{hyperref}
\hypersetup{
  pdftitle={The reduced group C*-algebra of SL3(Z) does not have the approximation property},
  pdfauthor={Tim de Laat},
  pdfsubject={Banach space approximation property and finite interval averages}}

\definecolor{proofcommentgreen}{RGB}{0,110,45}

\newcommand{\ptensor}{\widehat\otimes_\pi}
\newcommand{\dnorm}[1]{\left\|#1\right\|_{\Delta}}
\DeclareMathOperator{\SL}{SL}

\DeclareMathOperator{\Tr}{Tr}
\DeclareMathOperator{\dist}{dist}
\theoremstyle{definition}
\newtheorem{theorem}{Theorem}[section]
\newtheorem{proposition}[theorem]{Proposition}
\newtheorem{lemma}[theorem]{Lemma}
\numberwithin{equation}{section}

\title[$C^*_\lambda(\SL_3(\mathbb{Z}))$ does not have the approximation property]{\boldmath The reduced group $C^*$-algebra of $\SL_3(\pmb{\mathbb{Z}})$ does not have the approximation property}
\author{Tim de Laat}
\address{Mathematisches Seminar, Christian-Albrechts-Universit\"at zu Kiel,\newline
Heinrich-Hecht-Platz 6, 24118 Kiel, Germany}
\email{delaat@math.uni-kiel.de}
\date{}

\begin{document}

\begin{abstract}
We prove that the reduced group $C^*$-algebra of $\SL_3(\mathbb{Z})$
does not have the Banach space approximation property. This vastly strengthens the theorem of Lafforgue and de la Salle that this
$C^*$-algebra does not have the operator space approximation property.
The proof combines Grothendieck's trace criterion with estimates
in the projective tensor norm on
$C^*_\lambda(\SL_3(\mathbb{Z}))^*\ptensor C^*_\lambda(\SL_3(\mathbb{Z}))$, obtained by adapting the
averaging strategy from Oppenheim's proof of Banach property~(T) for $\SL_3(\mathbb{Z})$.
\end{abstract}

\maketitle
\enlargethispage{6pt}

\section{Introduction}
\label{sec:intro}

A Banach space $E$ has the \textbf{approximation property}
(AP) if for every compact set $K\subset E$ and every
$\varepsilon>0$, there exists a bounded finite-rank operator
$T\colon E\to E$ such that for all $x \in K$,
\[
  \|Tx-x\|<\varepsilon.
\]
Grothendieck introduced this property in his work
on tensor products of Banach spaces and related it to traces of nuclear
operators \cite{Grothendieck,GrothendieckMemoir}.

For a Banach space $E$, let $J\colon E^*\ptensor E\to B(E)$ and
$\Tr\colon E^*\ptensor E\to\mathbb C$ be the continuous maps determined by
\[
J(f\otimes x)(y)=f(y)x \quad \textrm{and} \quad \Tr(f\otimes x)=f(x).
\]
Grothendieck's trace criterion states that $E$ has the AP if and only if
$\Tr u=0$ whenever $J(u)=0$; see \cite[Appendice~2, p.~96]{Grothendieck}.
Some relevant background on the AP is recalled in Section~\ref{sec:tensors}. 

Grothendieck asked whether every Banach space has the AP
\cite[Appendice~2, p.~96]{Grothendieck}. In 1973,
Enflo answered this question negatively by constructing a
separable Banach space without the AP \cite{Enflo}. Since every Banach
space with a Schauder basis has the AP, this example also answered
Banach's basis problem, asking whether every separable Banach space has
a Schauder basis. Davie later gave a simpler example of a Banach space without the AP
\cite{Davie}, and several further examples have been found since.

Szankowski proved that $B(\ell^2)$ does not have the AP
\cite{Szankowski}. As de la Salle pointed out \cite{SalleKakeya},
this is the only known ``natural'' example of a Banach space without the
AP. The space $B(\ell^2)$ is not separable, and in \cite[\S2.2]{SalleICM}, de la Salle suggested the reduced group
$C^*$-algebra $C^*_\lambda(\SL_3(\mathbb Z))$ and the
universal group $C^*$-algebra $C^*(\mathbb F_2)$ as two serious candidates
for natural separable Banach spaces without the AP. The question whether
$C^*_\lambda(\SL_3(\mathbb Z))$ has the AP is, in fact, much older; see e.g.~\cite[Chapter~11]{EffrosRuanBook}.

The aim of this article is to answer this question negatively.

\begin{theorem}\label{thm:main}
There exist a null sequence $(b_j)_{j\ge1}$ in
$C^*_\lambda(\SL_3(\mathbb{Z}))$ and a constant $\eta>0$ such that for $K:=\{0\}\cup\{b_j:j\ge1\}$, we have
\[
  \sup_{x\in K}\|Tx-x\|\ge\eta
\]
for every bounded finite-rank operator
$T\colon C^*_\lambda(\SL_3(\mathbb{Z}))\to C^*_\lambda(\SL_3(\mathbb{Z}))$.
In particular, the Banach space $C^*_\lambda(\SL_3(\mathbb{Z}))$ does not have the AP.
\end{theorem}

To the knowledge of the author, $C^*_\lambda(\SL_3(\mathbb Z))$ is the first exact
$C^*$-algebra without the AP.

The proof of Theorem \ref{thm:main} uses the aforementioned trace criterion of Grothendieck, combined with averaging methods used in establishing Banach property~(T) for higher-rank lattices
(see \cite{BFGM,BHV} for background). Oppenheim proved
that for every $n\ge3$, the group $\SL_n(\mathbb Z)$ has Banach
property~(T) with respect to all uniformly convex Banach spaces
\cite{Oppenheim}. His proof compares products of averages over finite
intervals in the elementary subgroups of $\SL_3(\mathbb Z)$. The
author and de la Salle proved that every isometric action
of a higher-rank simple Lie group or of a lattice in such a group on a uniformly convex Banach space has a fixed point \cite{LaatSalle},
the proof of which uses Gaussian averages on real root subgroups. Together with earlier results in the non-Archimedean setting, this confirmed a conjecture of
Bader, Furman, Gelander and Monod \cite[Conjecture~1.6]{BFGM}. We adapt
the averaging strategy in Oppenheim's proof and replace uniform
convexity by an estimate in the projective tensor norm. A detailed outline of the proof is given in Section~\ref{subsec:proofoutline}.

\subsection{Related approximation properties and results}
For reduced group $C^*$-algebras, the AP is closely tied to
approximation properties of the underlying group; see
\cite[Chapter 12]{BrownOzawa}. If a countable discrete group $\Gamma$ is amenable, then
$C^*_\lambda(\Gamma)$ is nuclear, and in particular, it has the AP. Haagerup
proved that $C^*_\lambda(\mathbb F_2)$ also has the AP, although it is
not nuclear \cite{Haagerup}. (In fact, it even has the metric
approximation property, i.e., the operators $T$ can be chosen with
$\|T\|\le1$.) Hence, non-amenability is not an obstruction to the AP.

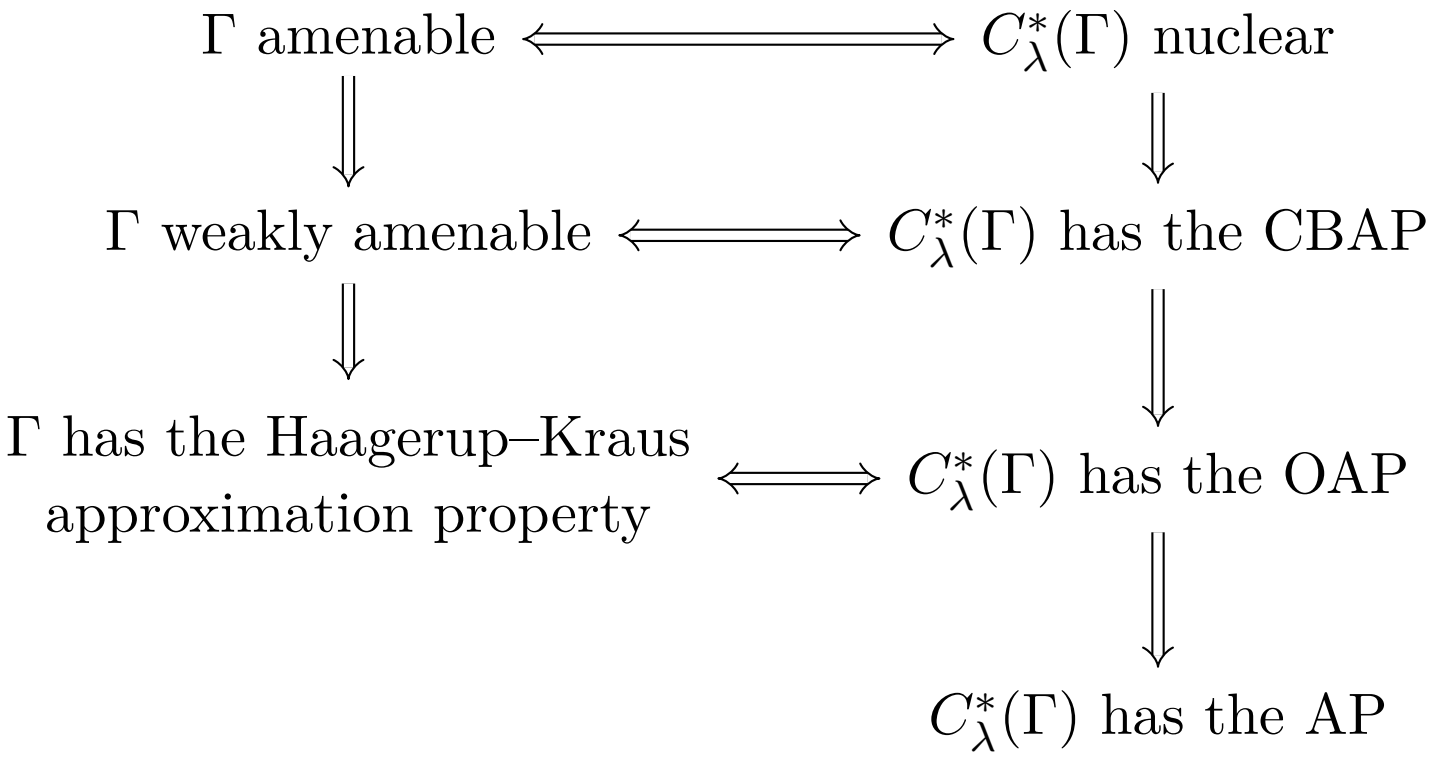
\begin{figure}[ht]
\centering
\begin{tikzcd}[column sep=2.5em, row sep=1.6em]
\Gamma\text{ amenable}
  \arrow[r, Leftrightarrow] \arrow[d, Rightarrow]
& C^*_\lambda(\Gamma)\text{ nuclear}
  \arrow[d, Rightarrow] \\
\Gamma\text{ weakly amenable}
  \arrow[r, Leftrightarrow] \arrow[d, Rightarrow]
& C^*_\lambda(\Gamma)\text{ has the CBAP}
  \arrow[d, Rightarrow] \\
\begin{tabular}{@{}c@{}}$\Gamma$ has the Haagerup--Kraus\\
  approximation property\end{tabular}
  \arrow[r, Leftrightarrow]
& C^*_\lambda(\Gamma)\text{ has the OAP}
  \arrow[d, Rightarrow] \\
& C^*_\lambda(\Gamma)\text{ has the AP}
\end{tikzcd}
\caption{Approximation properties of a discrete group $\Gamma$ and of
$C^*_\lambda(\Gamma)$.}
\label{fig:approximation-properties}
\end{figure}

Weak amenability, as introduced by De Canni\`ere and Haagerup
\cite{CanniereHaagerup}, is a weakening of amenability that still implies
the AP. More precisely, if a discrete group $\Gamma$ is weakly amenable,
then $C^*_\lambda(\Gamma)$ has the completely bounded approximation
property (CBAP) and hence the AP. Later, Haagerup and Kraus introduced an
approximation property for locally compact groups \cite{HaagerupKraus},
which we call the Haagerup--Kraus approximation property (to distinguish
it from the AP), which is strictly weaker than weak amenability. For a discrete group $\Gamma$, the
Haagerup--Kraus approximation property is equivalent to the operator
approximation property (OAP) of $C^*_\lambda(\Gamma)$. The OAP was introduced by Effros and
Ruan \cite{EffrosRuan}, and it implies the AP. We recall the CBAP and
the OAP in Section~\ref{sec:approx}, and the relations
between all these properties are summarized in Figure~\ref{fig:approximation-properties}.

Cowling and Haagerup proved that connected simple Lie groups with finite
center and real rank one are weakly amenable \cite{CowlingHaagerup}.
In contrast, Haagerup proved that connected simple Lie groups with
finite center and real rank at least two are not weakly amenable
\cite{HaagerupCBAP}. Lafforgue and de la Salle proved that
$\SL_3(\mathbb R)$ does not have the Haagerup--Kraus approximation
property \cite{LafforgueSalle}. Since a lattice in a locally compact
group has this property if and only if the group has it
\cite{HaagerupKraus}, $\SL_3(\mathbb Z)$ was the first exact discrete
group without it, and $C^*_\lambda(\SL_3(\mathbb Z))$ the first exact
$C^*$-algebra without the OAP \cite[Theorem~C]{LafforgueSalle}. Haagerup and the author generalized the results of
Lafforgue and de la Salle and proved that connected simple Lie groups
with real rank at least two and their lattices do not have the Haagerup--Kraus approximation property
\cite{HaagerupLaat,HaagerupLaatII} (see also \cite{HaagerupKnudbyLaat}).


Since the OAP implies the AP, Theorem~\ref{thm:main} vastly strengthens the
result of Lafforgue and de la Salle that $C^*_\lambda(\SL_3(\mathbb Z))$
does not have the OAP \cite[Theorem~C]{LafforgueSalle}. Their proof works
with Fourier multipliers, to which the OAP of $C^*_\lambda(\Gamma)$ can be
reduced (see \cite[Section~2]{HaagerupKraus}); this reduction uses the
approximation on $\mathcal K(\ell^2)\otimes_{\min}C^*_\lambda(\Gamma)$ and
does not apply to the AP.

\subsection{Outline of the proof}
\label{subsec:proofoutline}
Let $A:=C^*_\lambda(\SL_3(\mathbb Z))$. We construct tensors $u_n$ in the
algebraic tensor product $A^*\otimes A$ satisfying
\begin{equation}\label{eq:intro-estimates}
\Tr(u_n)=1,\qquad
\|J(u_n)\|\le2^{-n/2}\quad\text{and}\quad
\|u_{n+1}-u_n\|_\pi\le Cn2^{-n/2},
\end{equation}
where $C>0$ is a uniform constant. The sequence $(u_n)_n$ converges to some $u\in A^*\ptensor A$, and the
continuity of $J$ and $\Tr$ gives $J(u)=0$ and $\Tr u=1$. By
Grothendieck's trace criterion, it follows that $A$ does not have the AP.

Let $\tau$ be the canonical trace on $A$ and $\lambda$ the left-regular
representation. For $g\in\SL_3(\mathbb Z)$, we define
$f_g\colon A\to\mathbb C$ by
$f_g(a):=\tau(\lambda_g^*a)=\langle a\delta_1,\delta_g\rangle$, and for a
finitely supported function $c\colon\SL_3(\mathbb Z)\to\mathbb C$, we set
\[
\Delta(c):=\sum_gc(g)f_g\otimes\lambda_g
\quad\textrm{and}\quad
\dnorm{c}:=\|\Delta(c)\|_\pi.
\]
We have $\Tr(\Delta(c))=\sum_gc(g)$ and $\|J(\Delta(c))\|\le\|c\|_2$.
Hence, it suffices to construct finitely supported probability measures
$Q_n$ on $\SL_3(\mathbb Z)$ such that
$\|Q_n\|_2\le2^{-n/2}$ and $\dnorm{Q_{n+1}-Q_n}\le Cn2^{-n/2}$. Indeed,
$u_n:=\Delta(Q_n)$ then defines a sequence satisfying \eqref{eq:intro-estimates}.

The measures $Q_n$ 
are (convolution) products of uniform interval averages in
the six root subgroups of $\SL_3(\mathbb Z)$, and we compare them using
Oppenheim's finite interval comparisons \cite[Sections~5--6]{Oppenheim}
(see \cite[Section~1.1 and Proposition~4.3]{LaatSalle} for a continuous
counterpart). We pass from $Q_n$ to $Q_{n+1}$ through a sequence of
moves, where each move changes three consecutive factors, which lie in
an integer Heisenberg subgroup; convolution by the remaining factors does
not increase its cost.

In such a Heisenberg subgroup, let $x,y,z$ satisfy $[x,y]=z$ and $[x,z]=[y,z]=1$,
where $[g,h]:=g^{-1}h^{-1}gh$. For positive integers $R,S,D$, let
\[
X_R:=\frac1R\sum_{a=0}^{R-1}\delta_{x^a},\qquad
Y_S:=\frac1S\sum_{b=0}^{S-1}\delta_{y^b},\qquad
Z_D:=\frac1D\sum_{c=0}^{D-1}\delta_{z^c}
\]
be the uniform probability measures on the first $R$, $S$ and $D$
non-negative powers of $x$, $y$ and $z$, respectively, where $\delta_g$
is the Dirac function at $g$. With $B:=\min\{R,S,D,RS/D\}$, we prove
\begin{alignat}{2}
\dnorm{X_RY_S(Z_D-Z_{2D})}&\le CB^{-1/2}
  &\qquad&\text{if } B\ge2,\label{eq:sketch-central}\\
\dnorm{X_RZ_DY_S-Y_SZ_DX_R}&\le2RS/D
  &&\text{for all } R,S,D.\label{eq:sketch-switch}
\end{alignat}
The first
bound controls doubling the central interval when $B$ is large, and the
second controls exchanging the horizontal factors when $RS/D$ is small.

The first bound is the new analytic input, replacing uniform convexity in
Oppenheim's proof of Banach property~(T) by an estimate in the
projective tensor norm on $A^*\ptensor A$. We partition the horizontal
rectangle into lattice segments in translates of abelian subgroups, and
on each translate we bound the projective tensor norm from above (see Lemma~\ref{lem:abelian}). The commutator relation produces
a quadratic exponential sum, paired with the Fourier transform of
$Z_D-Z_{2D}$ at the same frequency. The latter vanishes at the trivial
character and decays away from it; together with the quadratic estimate,
this gives a uniform bound for the product. Summing over the segments
proves the estimate (see Proposition~\ref{prop:central}).

To pass from $Q_n$ to $Q_{n+1}$, we change the interval lengths step by
step, through an intermediate product in which the six root subgroups
appear in a different order.
Each central change takes place in a triple whose parameter $B$ is of
order at least $2^n$, so its cost is $O(2^{-n/2})$ by \eqref{eq:sketch-central}, and $O(n)$ such changes
suffice. The lengths are arranged so that, whenever two horizontal factors
are exchanged, the central interval is much longer than the product of
their lengths; by \eqref{eq:sketch-switch}, the few switches are then
negligible. Hence, $\dnorm{Q_{n+1}-Q_n}\le Cn2^{-n/2}$ (see
Proposition~\ref{prop:path}). The bound $\|Q_n\|_2\le2^{-n/2}$ holds,
since $Q_n$ is at least as spread out as its first factor, which is
uniform on $2^n$ elements.

Finally, we extract the compact set from $u$. The increments
$u_{n+1}-u_n$ decay fast enough to let the second tensor factors tend to
zero while the first factors stay summable, so we can write
$u=\sum_j\ell_j\otimes b_j$ with $b_j\to0$ and $M:=\sum_j\|\ell_j\|<\infty$.
For a bounded finite-rank operator $T$, the condition $J(u)=0$ forces
$\sum_j\ell_j(Tb_j)=0$, whereas $\sum_j\ell_j(b_j)=\Tr u=1$. Hence, $T$
cannot be uniformly close to the identity on
$K:=\{0\}\cup\{b_j:j\ge1\}$, and Theorem~\ref{thm:main} holds with
$\eta=M^{-1}$ (see Lemma~\ref{lem:trace}).

\subsection{Organization}
This article is organized as follows. In Section~\ref{sec:tensors}, we
recall the CBAP, the OAP and the projective tensor product, and we
discuss the trace obstruction (Lemma~\ref{lem:trace}). In
Section~\ref{sec:diagonal}, we introduce
the diagonal tensors $\Delta(c)$ and estimate their projective norm for
coefficients supported on abelian cosets (Lemma~\ref{lem:abelian}). In
Section~\ref{sec:heisenberg}, we prove the two local estimates in an
integer Heisenberg subgroup, namely the change of the central scale
(Proposition~\ref{prop:central}) and the switching estimate
(Lemma~\ref{lem:switch}), using an elementary bound for quadratic
exponential sums (Lemma~\ref{lem:quadratic}). In
Section~\ref{sec:roots}, we combine these estimates along the six root
subgroups of $\SL_3(\mathbb Z)$ (Proposition~\ref{prop:path}) and
construct the limiting tensor; this proves
Theorem~\ref{thm:main}.

\subsection*{AI Statement}
AI tools contributed substantially to this article. The global strategy of the
proof is mine: I proposed to combine Grothendieck's trace criterion with
the averaging strategy from Oppenheim's proof of Banach property~(T) for
$\SL_3(\mathbb Z)$. The main challenge was the change of the central scale
in an integer Heisenberg subgroup, which is the step in which Oppenheim's
proof uses the uniform convexity of the Banach space on which the group is represented.
I asked ChatGPT 6 Astra (OpenAI) to come up with a proof based on this strategy.
It gave a complete proof of Theorem~\ref{thm:main} that follows this strategy.
Its key new ingredients are the central-scale estimate (Proposition~\ref{prop:central}) and the
use of Fourier analysis on abelian subgroups (Lemma~\ref{lem:abelian}).

ChatGPT 6 Astra and ChatGPT 6.2 Sol (OpenAI) and Claude Fable 5.2
and Claude Opus 5.5 (Anthropic) were used to reformulate the proof and to draft and
revise the text of this article. All statements, proofs
and references have been verified by the author.

I intend to produce a completely human-written version of this article.

\subsection*{Acknowledgements}
I thank Mikael de la Salle and Samir Hamad for important valuable discussions.

\section{Preliminaries}
\label{sec:tensors}

All Banach spaces are complex.

\subsection{Approximation properties}
\label{sec:approx}

A $C^*$-algebra $A$ has the \textbf{completely bounded approximation property} (CBAP) if
there exist a constant $C>0$ and a net of completely bounded finite-rank
maps $T_\alpha\colon A\to A$ such that $\|T_\alpha\|_{\mathrm{cb}}\le C$
for all $\alpha$ and
\[
\lim_\alpha\|T_\alpha x-x\|=0,\qquad x\in A.
\]
It has the \textbf{operator approximation property} (OAP) if there is a
net of completely bounded finite-rank maps $T_\alpha\colon A\to A$ such
that
\[
\lim_\alpha
\|(\mathrm{id}_{\mathcal K(\ell^2)}\otimes T_\alpha)x-x\|=0,
\qquad
  x\in\mathcal K(\ell^2)\otimes_{\min}A.
\]
Here $\mathcal K(\ell^2)$ denotes the compact operators on $\ell^2$, and
$\otimes_{\min}$ is the minimal tensor product. The
OAP does not impose a uniform bound on the completely bounded norms. The CBAP implies the OAP, which in turn implies the AP.

\subsection{Projective tensor product and the trace obstruction}

For Banach spaces $E$ and $F$, the \textbf{projective norm} on the algebraic tensor product $E\otimes F$
is defined by
\[
\|w\|_\pi:=\inf\left\{\sum_{i=1}^n\|x_i\|\|y_i\|:
w=\sum_{i=1}^nx_i\otimes y_i\right\}.
\]
We write $E\ptensor F$ for the (completed) \textbf{projective tensor
product}. We have $\|x\otimes y\|_\pi=\|x\|\|y\|$. If
$S\colon E\to E'$ and $T\colon F\to F'$ are bounded, then $S\otimes T$
extends to the completions with norm at most $\|S\|\|T\|$
(see \cite[Chapter~2]{Ryan}).

For a Banach space $E$, consider the maps $J\colon E^*\ptensor E\to B(E)$ and
$\Tr\colon E^*\ptensor E\to\mathbb C$ defined in
Section~\ref{sec:intro}. For every $w=\sum_if_i\otimes x_i$, both $\|J(w)\|$ and
$|\Tr w|$ are bounded by $\sum_i\|f_i\|\|x_i\|$. Hence, the maps are
well defined and extend continuously with norm at most one.

In this article, we use the following quantitative version of Grothendieck's trace criterion for the AP.

\begin{lemma} \label{lem:trace}
Let $E$ be a Banach space, and let $(\ell_j)_{j\ge1}$ in $E^*$ and $(b_j)_{j\ge1}$ in $E$
satisfy $M:=\sum_j\|\ell_j\|<\infty$ and $b_j\to0$. Suppose that
$u=\sum_j\ell_j\otimes b_j$ satisfies $J(u)=0$ and $\Tr u=1$.
Then the set $K:=\{0\}\cup\{b_j:j\ge1\}$ is compact, and every bounded
finite-rank operator $T\colon E\to E$ satisfies
\[
  \sup_{x\in K}\|Tx-x\| \ge M^{-1}.
\]
\end{lemma}

Note that the lower bound in the above lemma is independent of $\|T\|$.

\section{Diagonal tensors}
\label{sec:diagonal}

In this section, we introduce the diagonal tensors $\Delta(c)$, which
turn finitely supported functions on a discrete group into tensors in
$A^*\ptensor A$, and we prove their basic properties. We then identify
$\dnorm{c}$ for functions supported on an abelian coset with a scalar
Fourier supremum (Lemma~\ref{lem:abelian}). This identity is the analytic
tool behind the central-scale estimate in Section~\ref{sec:heisenberg}.

\subsection{Definition and basic properties}

Let $\Gamma$ be a countable discrete group, let $\lambda$ be its left-regular representation on $\ell^2(\Gamma)$ and put
$A:=C^*_\lambda(\Gamma)$. We write $\delta_g$ for the Dirac function at
$g$ and for the corresponding basis vector, so that
$\lambda_g\delta_h=\delta_{gh}$. The \textbf{canonical trace}
is given by $\tau(a):=\langle a\delta_1,\delta_1\rangle$.

We identify the group algebra $\mathbb C[\Gamma]$ with the finitely
supported complex functions on $\Gamma$. Its multiplication is the
convolution product, which is given by
\[
(c_1c_2)(g)=\sum_{h\in\Gamma}c_1(h)c_2(h^{-1}g).
\]
A \textbf{probability measure} in $\mathbb C[\Gamma]$ is a non-negative (finitely supported) function $c \colon \Gamma \to \mathbb{C}$ such that $\sum_g c(g)=1$.
For $g\in\Gamma$ and $c\in\mathbb C[\Gamma]$,
define
\begin{equation}\label{eq:diagonal}
f_g(a):=\tau(\lambda_g^*a),\qquad
\Delta(c):=\sum_gc(g)f_g\otimes\lambda_g,\qquad
\dnorm{c}:=\|\Delta(c)\|_\pi,
\end{equation}
as in the introduction. Since $f_g(a)=\langle a\delta_1,\delta_g\rangle$, we have
$\|f_g\|=\|\lambda_g\|=1$ and $f_g(\lambda_h)=\delta_{g,h}$.
In particular, $\dnorm{c}\le\|c\|_1$.

\begin{lemma}\label{lem:diagonal}
Let $c\in\mathbb C[\Gamma]$. Then
\begin{equation}\label{eq:trace-operator}
\Tr\Delta(c)=\sum_gc(g),\qquad
J(\Delta(c))\lambda_g=c(g)\lambda_g,\qquad
\|J(\Delta(c))\|\le\|c\|_2.
\end{equation}
If $c$ is a probability measure, then $\dnorm{c}=1$. Moreover,
\begin{equation}\label{eq:translation}
\dnorm{\delta_ac\delta_b}=\dnorm{c}\quad\textrm{and}\quad
\dnorm{\mu c\nu}\le\dnorm{c}
\end{equation}
for $a,b\in\Gamma$ and probability measures $\mu,\nu\in\mathbb C[\Gamma]$.
\end{lemma}

\begin{proof}
The identities in \eqref{eq:trace-operator} follow from
$f_g(\lambda_h)=\delta_{g,h}$. For $x\in A$, the Cauchy--Schwarz
inequality gives
\begin{align*}
\|J(\Delta(c))x\|
&\le\sum_g|c(g)f_g(x)|
\le\|c\|_2\left(\sum_g|f_g(x)|^2\right)^{1/2}\\
&=\|c\|_2\|x\delta_1\|_2
\le\|c\|_2\|x\|.
\end{align*}
For a probability measure, it is clear that $\dnorm{c}=1$. The translation invariance is straightforward. The convolution identity
\[
\mu c\nu=\sum_{a,b}\mu(a)\nu(b)\,\delta_ac\delta_b
\]
expresses the left-hand side as a convex combination of translates.
The triangle inequality proves the remaining assertion.
\end{proof}

\subsection{Coefficients on abelian cosets}

Let $(\Omega,ds)$ be a probability space, and let $F$ be a Banach space.
The identification $L^1(\Omega)\ptensor F=L^1(\Omega;F)$
(see \cite[Example~2.19]{Ryan}) gives
\begin{equation}\label{eq:bochner}
\left\|\sum_{i=1}^nv_i\otimes y_i\right\|_\pi
\le\int_\Omega\left\|\sum_{i=1}^nv_i(s)y_i\right\|\,ds
\end{equation}
for $v_i\in L^1(\Omega)$ and $y_i\in F$.

For a discrete abelian group $H$, its dual $\widehat H$ is the compact
group of homomorphisms from $H$ to the unit circle, with the topology
of pointwise convergence. We use the normalized Haar measure on
$\widehat H$.

\begin{lemma}\label{lem:abelian}
Let $H\le\Gamma$ be abelian and let $a,b\in\Gamma$. If
$c\in\mathbb C[\Gamma]$ is supported on $aHb$, then
\begin{equation}\label{eq:abelian}
\dnorm{c}=\sup_{\chi\in\widehat H}
\left|\sum_{h\in H}c(ahb)\chi(h)\right|.
\end{equation}
\end{lemma}

\begin{proof}
By \eqref{eq:translation}, we can assume that $a=b=1$. Compression to
$\ell^2(H)$ gives a contraction
$E_H\colon A\to C^*_\lambda(H)$, since it sends $\lambda_g$ to zero
for $g\notin H$ and to the left translation by $g$ for $g\in H$.
The subgroup inclusion $C^*_\lambda(H)\to A$ is isometric. Indeed,
$\ell^2(\Gamma)$ is the orthogonal sum of the invariant spaces
$\ell^2(Hg)$, and the representation on each is a copy of the left-regular representation of $H$.

Put $K:=\widehat H$ and write $\chi_h(s):=s(h)$. Fourier transformation
identifies $C^*_\lambda(H)$ with $C(K)$, taking $\lambda_h$ to
$\chi_h$. The characters of $H$ separate points, so the invariance of the Haar measure
gives orthogonality of the functions $\chi_h$. Their span is dense in
$C(K)$ by the Stone--Weierstrass theorem. Hence they form an orthonormal
basis of $L^2(K)$, and the
unitary $\delta_h\mapsto\chi_h$ takes left translation to
multiplication by $\chi_h$. Since the Haar measure has full support,
multiplication by a continuous function has norm equal to its supremum
norm. This proves the stated isometric identification.

There are contractions
\[
j\colon L^1(K)\to A^*,\qquad
j(v)(x)=\int_Kv(s)E_H(x)(s)\,ds,
\qquad i\colon C(K)\to A,
\]
where $i$ is the subgroup inclusion. Character orthogonality gives
$j(\overline{\chi_h})(\lambda_g)=\delta_{h,g}$ for every $g\in\Gamma$.
Hence $j(\overline{\chi_h})=f_h$ by density. The algebraic tensor
\[
w=\sum_{h\in H}c(h)\overline{\chi_h}\otimes\chi_h
\in L^1(K)\otimes C(K)
\]
satisfies $(j\otimes i)w=\Delta(c)$. By contractivity and
\eqref{eq:bochner},
\[
\dnorm{c}\le\|w\|_\pi
\le\int_K\sup_{t\in K}
\left|\sum_hc(h)\overline{s(h)}t(h)\right|\,ds
=\sup_{\chi\in K}\left|\sum_hc(h)\chi(h)\right|.
\]
The last equality holds because $t\mapsto s^{-1}t$ is a bijection of
$K$ for every $s$.

For the reverse inequality, fix $\chi\in K$ and define the isometry
$R_\chi\colon C(K)\to C(K)$ by $(R_\chi v)(s):=v(\chi s)$.
The operator $T_\chi:=iR_\chi E_H\colon A\to A$ is a contraction and
satisfies $T_\chi(\lambda_h)=\chi(h)\lambda_h$ for every $h\in H$.
By the contractivity of $\Tr$ and $\mathrm{id}_{A^*}\otimes T_\chi$, we have
\[
\left|\sum_hc(h)\chi(h)\right|
=\left|\Tr\bigl((\mathrm{id}_{A^*}\otimes T_\chi)\Delta(c)\bigr)\right|
\le\|\Delta(c)\|_\pi.
\]
Taking the supremum over $\chi\in K$ gives the reverse inequality.
This proves the lemma.
\end{proof}

\section{Interval averages in a Heisenberg subgroup}
\label{sec:heisenberg}

In this section, we compare products of uniform measures on finite
intervals in the three elementary subgroups of an integer Heisenberg group.
We prove the central-scale estimate in Proposition~\ref{prop:central}
and the switching estimate in Lemma~\ref{lem:switch}. These are the two
local estimates used in Section~\ref{sec:roots}.

To change the central scale, we partition a rectangle of horizontal
coordinates into integer line segments. Each segment gives a measure
on an abelian coset, whose Fourier transform contains a quadratic
phase. To switch the horizontal factors, we count the endpoints changed
by translating the central interval. All measures in this section have
finite support.

Constants denoted by $C$ are absolute and can change from one occurrence
to the next.

\subsection{Interval measures and quadratic sums}

We write $e(t):=\exp(2\pi it)$ and $\mathbb{T}:=\mathbb{R}/\mathbb{Z}$.
For every positive integer $N$, define
\begin{equation}\label{eq:interval}
q_N(k):=\frac1N\mathbf{1}_{\{0,\ldots,N-1\}}(k) \quad \textrm{and} \quad
F_N(\theta):=\sum_{k\in\mathbb{Z}}q_N(k)e(k\theta).
\end{equation}

\begin{lemma}\label{lem:interval}
Let $N,D$ be positive integers. For every integer $h$,
\begin{equation}\label{eq:interval-shift}
\|q_N(\cdot-h)-q_N\|_1
=2\min\{1,|h|/N\}.
\end{equation}
For $\theta\in\mathbb{R}$ with
$t=\dist(\theta,\mathbb{Z})>0$,
\begin{equation}\label{eq:interval-symbol}
|F_D(\theta)-F_{2D}(\theta)|
\le C\min\{Dt,(Dt)^{-1}\}.
\end{equation}
The difference on the left vanishes when $t=0$.
\end{lemma}

\begin{proof}
The two intervals defining $q_N(\cdot-h)$ and $q_N$ overlap in
$\max\{N-|h|,0\}$ integers. Their symmetric difference therefore has
$2\min\{N,|h|\}$ elements, which proves
\eqref{eq:interval-shift}.

Choose a representative of $\theta$ with absolute value $t\le1/2$.
Since $|e(s)-1|\le2\pi|s|$, we have
\[
|F_N(\theta)-1|
\le\frac{2\pi t}{N}\sum_{k=0}^{N-1}k
\le\pi Nt.
\]
For $t>0$, the geometric sum and the inequality
$|1-e(\theta)|\ge4t$ give
\[
|F_N(\theta)|
=\frac{|1-e(N\theta)|}{N|1-e(\theta)|}
\le\frac1{2Nt}.
\]
Applying these bounds with $N=D$ and $N=2D$ proves
\eqref{eq:interval-symbol}. At $t=0$, both Fourier transforms are
equal to one. This proves the lemma.
\end{proof}

The following lemma is the quadratic case of van der Corput's
second-derivative estimate \cite[Theorem~2.2]{GrahamKolesnik}. As usual
for exponential sums, the curvature of a phase function $f$ is the size
$|f''|$ of its second derivative. That theorem assumes an upper and a
lower bound for $|f''|$, and the ratio of these bounds is the curvature
ratio. For a non-empty interval $I=\{a+1,\ldots,b\}$, we apply that theorem
on $(a,b]$ to $f(x)=\xi x+\alpha x(x-1)/2$, whose curvature $|\alpha|$ is
constant. Taking $\lambda=|\alpha|=\beta$ and the curvature ratio
equal to one gives \eqref{eq:quadratic} with $b-a=m$. We include an elementary proof to make the
dependence on the curvature and the interval length explicit.

\begin{lemma}[Quadratic sums]\label{lem:quadratic}
Let $I$ be a finite interval of integers, let $m:=|I|$ and let
$\alpha\in\mathbb{R}\setminus\{0\}$. With $\beta:=|\alpha|$, we have
\begin{equation}\label{eq:quadratic}
\sup_{\xi\in\mathbb{R}}
\left|\sum_{j\in I}e\left(\xi j+\alpha\binom j2\right)\right|
\le C\left(m\sqrt\beta+\beta^{-1/2}\right).
\end{equation}
\end{lemma}

\begin{proof}
Without loss of generality, suppose that $I$ is a non-empty interval. Translating a non-empty
interval changes only the constant and linear coefficients of the
quadratic polynomial. Hence, it suffices to estimate
$\sum_{j=0}^{m-1}e(P(j))$, where $P$ is any real quadratic polynomial
with $|P''|=\beta$.
For $\beta\ge1/16$, the trivial bound $m\le4m\sqrt\beta$ suffices.
Suppose that $0<\beta<1/16$ and put $\eta=\sqrt\beta<1/4$.
Write
\[
z_j:=e(P(j))\quad \textrm{and} \quad d_j:=P(j+1)-P(j).
\]
The numbers $d_0,\ldots,d_{m-1}$ form a monotone arithmetic progression
with step of absolute value $\beta$.

We first count the indices with $\dist(d_j,\mathbb{Z})\le\eta$.
The interval traversed by the $d_j$, enlarged by $\eta$ at each end,
contains at most $m\beta+3$ integers. At most $2\eta/\beta+1$ terms
lie within distance $\eta$ of each such integer. Hence, the contribution
of these indices has absolute value at most
\[
(m\beta+3)(2\eta/\beta+1)
\le C\left(m\sqrt\beta+\beta^{-1/2}\right).
\]

For every remaining index, the number $d_j$ lies in an interval
$(r+\eta,r+1-\eta)$ for some integer $r$. For a fixed $r$, these
indices form a consecutive block $a,\ldots,b$, by monotonicity.
There are at most $m\beta+3$ non-empty blocks. On one such block, put
$v_j:=(1-e(d_j))^{-1}$. Summation by parts gives
\[
\sum_{j=a}^bz_j
=v_az_a-v_bz_{b+1}
 +\sum_{j=a+1}^b(v_j-v_{j-1})z_j.
\]
The term $z_{b+1}$ is defined even when $b=m-1$.
For $s\in(r+\eta,r+1-\eta)$, we have
\[
\frac1{1-e(s)}=\frac12+\frac i2\cot(\pi s),
\qquad
\left|\frac1{1-e(s)}\right|\le\frac1{4\eta}.
\]
The cotangent is monotone between consecutive integers. Hence the
numbers $v_j$ lie on a vertical line and move in one direction, so
\[
\sum_{j=a+1}^b|v_j-v_{j-1}|=|v_b-v_a|\le\frac1{2\eta}.
\]
Together with the two boundary terms, this bounds the block by
$1/\eta$. Summing over the blocks gives a bound
$(m\beta+3)/\eta\le C(m\sqrt\beta+\beta^{-1/2})$.
Combining the two contributions proves the lemma.
\end{proof}

\subsection{Changing the central scale}

Let $x,y,z\in\Gamma$ and let $\varepsilon\in\{1,-1\}$. We assume that
\[
xy=yxz^\varepsilon,
\qquad xz=zx,\qquad yz=zy,
\]
and that $(a,b,c)\mapsto x^ay^bz^c$ is injective on $\mathbb{Z}^3$.
We call the resulting subgroup an \textbf{integer Heisenberg subgroup}.
For positive integers $R,S,D$, put
\[
X_R:=\sum_aq_R(a)\delta_{x^a},\qquad
Y_S:=\sum_bq_S(b)\delta_{y^b},\qquad
Z_D:=\sum_cq_D(c)\delta_{z^c}.
\]
We take the norm $\|\cdot\|_\Delta$ in the ambient algebra
$C^*_\lambda(\Gamma)$. We keep $z$ fixed for both signs of the
commutator, since the interval measures are not invariant under
inversion.

\begin{lemma}\label{lem:heisenberg}
Let $x,y,z$ be group elements with $xy=yxz^\varepsilon$, where
$\varepsilon\in\{1,-1\}$ and $z$ commutes with $x$ and $y$.
For all $a,b,j,L\in\mathbb{Z}$,
\[
y^bx^a=x^ay^bz^{-\varepsilon ab},\qquad
(x^Ly)^j=x^{Lj}y^jz^{-\varepsilon L\binom j2},\qquad
(xy^L)^j=x^jy^{Lj}z^{-\varepsilon L\binom j2}.
\]
\end{lemma}

\begin{proof}
Conjugation gives $x^{-1}yx=yz^{-\varepsilon}$ and fixes $z$.
Hence $x^{-a}y^bx^a=y^bz^{-\varepsilon ab}$ for all integers $a,b$,
which proves the first identity. If
$\phi(j)=x^{Lj}y^jz^{-\varepsilon L\binom j2}$, then
\[
\phi(j)x^Ly
=x^{L(j+1)}y^{j+1}z^{-\varepsilon L(\binom j2+j)}
=\phi(j+1).
\]
Since $\phi(0)=1$, this recurrence proves the second identity for
positive and negative $j$. The third identity follows from the same
recurrence using $y^{Lj}x=xy^{Lj}z^{-\varepsilon Lj}$.
\end{proof}

The following counting lemma controls the line segments near the
boundary of the rectangle. No lower bound on the length of an
individual segment is needed.

\begin{lemma}\label{lem:line}
Let $R\ge S\ge1$ and $L\ge1$ be integers with $LS\le R$. For
$k\in\mathbb{Z}$, put
\[
I_k:=\{j\in\mathbb{Z}:0\le j<S,\ 0\le k+Lj<R\},
\qquad m_k:=|I_k|.
\]
Every non-empty $I_k$ is an interval of integers. Moreover,
\begin{equation}\label{eq:line-count}
\sum_km_k=RS,\qquad
\#\{k:I_k\ne\varnothing\}\le R+L(S-1)\le2R.
\end{equation}
\end{lemma}

\begin{proof}
The set $I_k$ is the intersection of two intervals of integers.
The bijection $(k,j)\mapsto(k+Lj,j)$ identifies all pairs with
$j\in I_k$ with the $RS$ integer points of the rectangle
$[0,R-1]\times[0,S-1]$. If $I_k$ is non-empty, then
$-L(S-1)\le k\le R-1$. There are $R+L(S-1)$ integers in this range,
and the last inequality follows from $LS\le R$.
\end{proof}

The following proposition plays the role of Oppenheim's central-scale
estimates \cite[Section~5 and Lemma~6.2]{Oppenheim} and the corresponding
Gaussian comparison of the author and de la Salle
\cite[Proposition~4.3]{LaatSalle}. Those arguments obtained decay from
uniform convexity. Here, instead, the finite intervals lead to scalar quadratic
sums on abelian cosets, and Lemma~\ref{lem:abelian} converts their
cancellation into a projective tensor estimate.

\begin{proposition}\label{prop:central}
Let $R,S,D$ be positive integers, and suppose that
$B:=\min\{R,S,D,RS/D\}$ satisfies $B\ge2$. For either sign of the
commutator,
\begin{equation}\label{eq:central}
\dnorm{X_RY_S(Z_D-Z_{2D})}\le CB^{-1/2}.
\end{equation}
The estimate also holds with the horizontal factors reversed.
\end{proposition}

\begin{proof}
Suppose first that $R\ge S$. Let $L\ge1$ be an integer with $LS\le R$,
and let $I_k,m_k$ be as in Lemma~\ref{lem:line}. With
$\rho:=q_D-q_{2D}$, we decompose the measure as a finite sum
\[
X_RY_S(Z_D-Z_{2D})=\sum_k\gamma_k,
\qquad
\gamma_k=\frac1{RS}\sum_{j\in I_k}\sum_{c\in\mathbb{Z}}
\rho(c)\delta_{x^{k+Lj}y^jz^c}.
\]
By Lemma~\ref{lem:heisenberg},
\begin{equation}\label{eq:heisenberg-line}
x^{k+Lj}y^jz^c
=x^k(x^Ly)^jz^{c+\varepsilon L\binom j2}.
\end{equation}
The subgroup $H=\langle x^Ly,z\rangle$ is free abelian of rank two.
Indeed, its generators commute, and the identity
$(x^Ly)^jz^c=x^{Lj}y^jz^{c-\varepsilon L\binom j2}$ together with
normal-coordinate injectivity proves their independence.
The measure $\gamma_k$ is supported on $x^kH$. Applying
Lemma~\ref{lem:abelian} and writing the characters of $H$ as
$(x^Ly)^jz^c\mapsto e(\xi j+\theta c)$ gives
\begin{equation}\label{eq:line-transform}
\dnorm{\gamma_k}\le\frac1{RS}
\sup_{\xi,\theta\in\mathbb{T}}
|F_D(\theta)-F_{2D}(\theta)|
\left|\sum_{j\in I_k}
e\left(\xi j+\varepsilon L\theta\binom j2\right)\right|.
\end{equation}

Put $t:=\dist(\theta,\mathbb{Z})$. At $t=0$, the central factor
vanishes. For $t>0$, choose the representative of $\theta$ in
$[-1/2,1/2]$. This does not change the phase, since
$\varepsilon L\binom j2$ is an integer. Lemmas~\ref{lem:interval}
and~\ref{lem:quadratic} bound the product in
\eqref{eq:line-transform} by
\[
C\min\{Dt,(Dt)^{-1}\}
\left(m_k\sqrt{Lt}+\frac1{\sqrt{Lt}}\right).
\]
For every $v>0$,
$\min\{v,v^{-1}\}\sqrt v\le1$ and
$\min\{v,v^{-1}\}/\sqrt v\le1$. Taking $v=Dt$ therefore gives
\[
\dnorm{\gamma_k}\le\frac C{RS}
\left(m_k\sqrt{\frac LD}+\sqrt{\frac DL}\right).
\]
We sum this bound over the non-empty intervals. By
\eqref{eq:line-count},
\begin{equation}\label{eq:slope-bound}
\dnorm{X_RY_S(Z_D-Z_{2D})}
\le C\left(\sqrt{\frac LD}+\frac1S\sqrt{\frac DL}\right)
\qquad(LS\le R).
\end{equation}
The vanishing of the central difference at the trivial character and
its decay away from that character have been used in a single bound.

We now choose
\[
L=\max\left\{1,\left\lfloor\frac{\min(R,D)}S\right\rfloor\right\}.
\]
This choice satisfies
\begin{equation}\label{eq:slope-choice}
LS\le R,\qquad D/L\ge B,\qquad LS^2/D\ge B/2.
\end{equation}
Indeed, if $\min(R,D)\ge S$, then
$\min(R,D)/(2S)\le L\le\min(R,D)/S$. Hence
$LS\le R$, $D/L\ge DS/\min(R,D)\ge S\ge B$ and
\[
\frac{LS^2}D
\ge\frac{S\min(R,D)}{2D}
=\frac12\min\{RS/D,S\}\ge B/2.
\]
Otherwise $D<S$, since $R\ge S$. In that case $L=1$, so
$LS=S\le R$, $D/L=D\ge B$ and $LS^2/D=S^2/D\ge S\ge B$.
Combining \eqref{eq:slope-bound} and \eqref{eq:slope-choice} proves
\eqref{eq:central} when $R\ge S$.

For $R<S$, choose $L=\max\{1,\lfloor\min(S,D)/R\rfloor\}$ and use
the lines $(a,b)=(j,k+Lj)$. Their integer segments satisfy the counting
lemma with $R,S$ exchanged. The relevant identity is
\[
x^jy^{k+Lj}z^c
=(xy^L)^jz^{c+\varepsilon L\binom j2}y^k.
\]
The subgroup $H'=\langle xy^L,z\rangle$ is free abelian of rank two
by normal-coordinate injectivity. Each segment is supported on the
right coset $H'y^k$. Applying Lemma~\ref{lem:abelian} to these right
cosets gives the same Fourier product. The preceding argument yields
\[
\dnorm{X_RY_S(Z_D-Z_{2D})}
\le C\left(\sqrt{\frac LD}+\frac1R\sqrt{\frac DL}\right)
\le CB^{-1/2},
\]
since $LR\le S$, $D/L\ge B$ and $LR^2/D\ge B/2$.

This proves the estimate for both signs, since the quadratic bound
depends only on $|\varepsilon L\theta|$. Finally, exchanging $x,y$
changes the sign of the commutator and exchanges $R,S$. The map
$(a,b,c)\mapsto y^ax^bz^c=x^by^az^{c-\varepsilon ab}$ remains
injective. Hence the same result applies to the reversed product,
without replacing $z$ by its inverse.
\end{proof}

\subsection{Switching the horizontal factors}

The preceding estimate is small when all four quantities defining $B$
are large. The switching estimate applies in the opposite range for
the ratio $RS/D$ and follows Oppenheim's commutator and translation
argument \cite[Theorem~5.2]{Oppenheim} (see also the Gaussian comparison
in \cite[Lemma~4.1]{LaatSalle}).

Switching the horizontal factors translates the central coordinate.
The interval translation formula bounds the cost by counting the
changed endpoints of a finite interval, and we average this bound over
the horizontal coordinates. This step uses no uniform convexity.

\begin{lemma}\label{lem:switch}
For positive integers $R,S,D$ and either sign of the commutator,
\begin{equation}\label{eq:switch}
\dnorm{X_RZ_DY_S-Y_SZ_DX_R}\le\frac{2RS}{D}.
\end{equation}
\end{lemma}

\begin{proof}
The commutation identity gives
$y^bz^cx^a=x^ay^bz^{c-\varepsilon ab}$. Hence
\[
X_RZ_DY_S-Y_SZ_DX_R
=\frac1{RS}\sum_{a=0}^{R-1}\sum_{b=0}^{S-1}\sum_{c\in\mathbb{Z}}
\bigl(q_D(c)-q_D(c+\varepsilon ab)\bigr)\delta_{x^ay^bz^c}.
\]
By \eqref{eq:interval-shift} and $\|\cdot\|_\Delta\le\|\cdot\|_1$,
\[
\dnorm{X_RZ_DY_S-Y_SZ_DX_R}
\le\frac2{DRS}\sum_{a=0}^{R-1}\sum_{b=0}^{S-1}ab
=\frac{(R-1)(S-1)}{2D}\le\frac{2RS}{D}.
\]
The translation bound depends only on $|\varepsilon ab|=ab$, so it
applies to both commutator signs. This proves the lemma.
\end{proof}

\section{Root-subgroup averages and the limiting tensor}
\label{sec:roots}

We now apply the Heisenberg estimates to the six elementary root
subgroups of $\SL_3(\mathbb{Z})$. The resulting comparison gives a
convergent sequence of algebraic tensors. We then construct a compact
set from their successive differences and apply the trace obstruction.

\subsection{Products of root-subgroup averages}

Let $\Gamma:=\SL_3(\mathbb{Z})$. For distinct $i,j\in\{1,2,3\}$ and
$a\in\mathbb{Z}$, put $u_{ij}(a):=I+aE_{ij}$, where $E_{ij}$ is the
corresponding matrix unit. For every integer $s\ge0$, define
\begin{equation}\label{eq:root-measures}
h_{ij}(s):=2^{-s}\sum_{a=0}^{2^s-1}\delta_{u_{ij}(a)}.
\end{equation}
The integer $s$ is the logarithm of the interval length. For every
integer $n\ge0$, consider the finitely supported probability measures
\begin{align}
P_n&:=h_{12}(n)h_{13}(3n)h_{23}(3n)
      h_{21}(3n)h_{31}(3n)h_{32}(n),\nonumber\\
Q_n&:=h_{23}(n)h_{13}(3n)h_{12}(3n)
      h_{32}(3n)h_{31}(3n)h_{21}(n).
\label{eq:root-words}
\end{align}
We use Oppenheim's finite interval averages and the two root orders in
\cite[Lemma~6.3]{Oppenheim}, with the two logarithmic scales $n$ and $3n$ in
place of his three scales. We compare consecutive terms of the second
sequence through the first sequence, following his sequence of changes.
Each change of scale takes place in the central factor of three
consecutive root averages; we verify its admissibility for our central
estimate below.

The following matrix calculation supplies the Heisenberg relations and
the injectivity of the integer coordinates.

\begin{lemma}\label{lem:steinberg}
Let $i,j,k\in\{1,2,3\}$ be distinct, and let $a,b,c\in\mathbb{Z}$. Then
\[
u_{ij}(a)u_{jk}(b)=u_{ik}(ab)u_{jk}(b)u_{ij}(a),
\]
and $u_{ik}(c)$ commutes with both other factors. Each product
\[
u_{ij}(a)u_{jk}(b)u_{ik}(c),\qquad
u_{jk}(b)u_{ij}(a)u_{ik}(c)
\]
determines $a,b,c$ uniquely.
\end{lemma}

\begin{proof}
We have $E_{ij}E_{jk}=E_{ik}$, and all other products of two matrices
among $E_{ij},E_{jk},E_{ik}$ vanish. Hence
\begin{align*}
u_{ij}(a)u_{jk}(b)u_{ik}(c)
 &=I+aE_{ij}+bE_{jk}+(ab+c)E_{ik},\\
u_{jk}(b)u_{ij}(a)u_{ik}(c)
 &=I+aE_{ij}+bE_{jk}+cE_{ik}.
\end{align*}
These formulas give the asserted relation and commutation identities.
In either formula, the $ij$ and $jk$ entries determine $a,b$, after
which the $ik$ entry determines $c$. This proves the lemma.
\end{proof}

\subsection{Comparison of the two orders}

\begin{proposition}\label{prop:path}
There is an absolute constant $C$ such that, for every integer $n\ge4$
and every $m\in\{n,n+1\}$,
\begin{equation}\label{eq:path-bound}
\dnorm{P_n-Q_m}\le Cn2^{-n/2}.
\end{equation}
\end{proposition}

\begin{proof}
Put $p:=n$, $q:=3n$, $p':=m$ and $q':=3m$. Write $ij[s]$ for $h_{ij}(s)$.
We follow the path in \cite[Lemma~6.3]{Oppenheim}, with the parameters
above. Each row in the following table is a convolution product.
\begin{center}
\renewcommand{\arraystretch}{1.15}
\begin{tabular}{@{}lcccccc@{}}
\toprule
 &\multicolumn{6}{c}{Consecutive root factors}\\
\midrule
$P_n$ &$12[p]$&$13[q]$&$23[q]$&$21[q]$&$31[q]$&$32[p]$\\
1 &$12[p]$&$13[q']$&$23[q]$&$21[q]$&$31[q']$&$32[p]$\\
2 &$12[p]$&$13[q']$&$23[p']$&$21[q]$&$31[q']$&$32[p]$\\
3 &$12[p]$&$13[q']$&$23[p']$&$21[p']$&$31[q']$&$32[p]$\\
4 &$23[p']$&$13[q']$&$12[p]$&$32[p]$&$31[q']$&$21[p']$\\
5 &$23[p']$&$13[q']$&$12[q']$&$32[p]$&$31[q']$&$21[p']$\\
$Q_m$ &$23[p']$&$13[q']$&$12[q']$&$32[q']$&$31[q']$&$21[p']$\\
\bottomrule
\end{tabular}
\end{center}
In the first step, we change the factors $13$ and $31$ successively.
In step~4, we reverse the first and last triples successively. Every
other step changes one factor. Each change of scale passes through
the intermediate dyadic lengths. We bound these central changes in the
projective tensor norm using Proposition~\ref{prop:central}; its
abelian-coset and scalar Fourier argument replaces Oppenheim's estimate
for uniformly convex spaces.

Write $u_{ij}:=u_{ij}(1)$, and for group elements $a$ and $b$, let
$[a,b]:=a^{-1}b^{-1}ab$ denote their commutator. By
Lemma~\ref{lem:steinberg}, the required relations are
\begin{align*}
[u_{12},u_{23}]&=u_{13},&
[u_{21},u_{32}]&=u_{31}^{-1},&
[u_{13},u_{21}]&=u_{23}^{-1},\\
[u_{23},u_{31}]&=u_{21},&
[u_{13},u_{32}]&=u_{12},&
[u_{12},u_{31}]&=u_{32}^{-1}.
\end{align*}
In each relation the central root commutes with the two outer roots,
and the integer coordinates are injective. The consecutive triples
whose central factors change are
\[
\begin{gathered}
(12,13,23),\quad(21,31,32),\quad(13,23,21),\\
(23,21,31),\quad(13,12,32),\quad(12,32,31).
\end{gathered}
\]
We always retain the generator $u_{ij}(1)$ of the central factor.
For a negative commutator we apply the case $xy=yxz^{-1}$ of
Proposition~\ref{prop:central}, with this same $z$. This keeps the
one-sided interval average unchanged.

Consider a change inside a word $\mu_1X_RZ_DY_S\mu_2$. The central
average commutes with $Y_S$, so Proposition~\ref{prop:central} applies
to the consecutive triple. The remaining factors are probability measures,
and \eqref{eq:translation} bounds the cost after convolution by these
factors. If the outer exponents are $s_1,s_2$ and the smaller central
exponent is $s$, then
\[
\log_2 B=\min\{s_1,s_2,s,s_1+s_2-s\}.
\]
This formula applies to increasing and decreasing lengths, since
negating a difference leaves its norm unchanged. The following table
lists the parameters along the path, with outer exponents given up to order.
\begin{center}
\renewcommand{\arraystretch}{1.15}
\begin{tabular}{@{}lccc@{}}
\toprule
Changed root & Outer exponents & Range of $s$
 & Lower bound for $s_1+s_2-s$\\
\midrule
$13,31$ &$(p,q)$&$q\le s<q'$&$p+q-q'$\\
$23$ &$(q',q)$&$p'\le s<q$&$q'$\\
$21$ &$(p',q')$&$p'\le s<q$&$p'+q'-q$\\
$12$ &$(q',p)$&$p\le s<q'$&$p$\\
$32$ &$(q',q')$&$p\le s<q'$&$q'$\\
\bottomrule
\end{tabular}
\end{center}
All outer and central exponents are at least $n$. Moreover,
$p+q-q'=4n-3m\ge n-3$ and $p'+q'-q=4m-3n\ge n$. Hence every entry in
the last column is at least $n-3$, and $B\ge2^{n-3}\ge2$.
An empty range requires no change.

The number of central changes is
\[
2(q'-q)+2(q-p')+2(q'-p)=8n+10(m-n).
\]
Each costs at most $C2^{-(n-3)/2}$, by
Proposition~\ref{prop:central}. In step~4, we apply
Lemma~\ref{lem:switch} to the triples
\[
12[p]\,13[q']\,23[p']
\quad\text{and}\quad
21[p']\,31[q']\,32[p].
\]
For the second triple, we use $x=u_{21}$, $y=u_{32}$ and $z=u_{31}$,
so the commutator sign is negative. Each switch costs at most
\[
2\cdot2^{p+p'-q'}=2\cdot2^{n-2m}\le2\cdot2^{-n}.
\]
Adding the costs along the path gives
\[
\dnorm{P_n-Q_m}
\le C(8n+10)2^{-(n-3)/2}+4\cdot2^{-n}
\le Cn2^{-n/2}.
\]
This proves the proposition.
\end{proof}

\subsection{The limiting tensor and the compact set}

We obtain convergence by summing the costs along the root path, as in
Oppenheim's argument. Oppenheim used his limiting averages to obtain
invariant vectors and Banach property~(T). Here the limit in the
projective tensor product gives a trace obstruction, since its associated
operator vanishes and its trace is one. The finite support of the root
averages then lets us construct the compact set directly from successive
tensor differences.

\begin{proof}[Proof of Theorem~\ref{thm:main}]
Let $A:=C^*_\lambda(\Gamma)$ and put $u_n:=\Delta(Q_n)$ for integers
$n\ge4$. Each $u_n$ belongs to the algebraic tensor product
$A^*\otimes A$. By Proposition~\ref{prop:path},
\begin{align*}
\|u_{n+1}-u_n\|_\pi
&=\dnorm{Q_{n+1}-Q_n}\\
&\le\dnorm{Q_{n+1}-P_n}+\dnorm{P_n-Q_n}
\le Cn2^{-n/2}.
\end{align*}
Since this bound is summable, the sequence converges to some
$u\in A^*\ptensor A$. By Lemma~\ref{lem:diagonal}, we have
$\Tr u_n=1$ and $\|u_n\|_\pi=1$.

Convolution by probability measures contracts the $\ell^\infty$-norm. Indeed,
for a probability measure $\nu$ and a non-negative $\mu\in\ell^1(\Gamma)$,
\[
(\mu\nu)(g)=\sum_h\mu(h)\nu(h^{-1}g)
\le\|\mu\|_\infty\sum_h\nu(h^{-1}g)=\|\mu\|_\infty.
\]
The first factor of $Q_n$ is $h_{23}(n)$, whose maximal mass is $2^{-n}$.
Hence
\[
\|Q_n\|_\infty\le2^{-n},\qquad
\|Q_n\|_2^2\le\|Q_n\|_\infty\|Q_n\|_1\le2^{-n}.
\]
By \eqref{eq:trace-operator}, we obtain
$\|J(u_n)\|\le2^{-n/2}$. Continuity of $J$ and $\Tr$ gives
\[
J(u)=0,\qquad \Tr u=1.
\]

We now construct a representation to which Lemma~\ref{lem:trace}
applies. Put $w_n:=u_{n+1}-u_n$. Since $w_n$ is algebraic, choose a finite
representation
\[
w_n=\sum_{k=1}^{r_n}f_{n,k}\otimes a_{n,k},\qquad
\sum_{k=1}^{r_n}\|f_{n,k}\|\|a_{n,k}\|
\le\|w_n\|_\pi+2^{-n}.
\]
We discard zero terms, and use the empty representation if $w_n=0$.
For each remaining term, define
\[
b_{n,k}:=2^{-n/4}\frac{a_{n,k}}{\|a_{n,k}\|},\qquad
\ell_{n,k}:=2^{n/4}\|a_{n,k}\|f_{n,k}.
\]
Then $\ell_{n,k}\otimes b_{n,k}=f_{n,k}\otimes a_{n,k}$ and
$\|b_{n,k}\|=2^{-n/4}$. Moreover,
\[
\sum_{k=1}^{r_n}\|\ell_{n,k}\|
\le2^{n/4}\bigl(Cn2^{-n/2}+2^{-n}\bigr)
=Cn2^{-n/4}+2^{-3n/4}.
\]
This bound is summable in $n$.

For the initial finite block, use
\[
u_4=\sum_{g\in\operatorname{supp}Q_4}Q_4(g)f_g\otimes\lambda_g.
\]
The sum of the norms of its first factors is one, and all its second
factors have norm one. List this block first, followed by the blocks
above in increasing order of $n$. This gives a representation
\[
u=\sum_j\ell_j\otimes b_j,\qquad
\sum_j\|\ell_j\|<\infty,\qquad b_j\longrightarrow0.
\]
Indeed, each block is finite and the second-factor norms in the $n$th
block equal $2^{-n/4}$. If there are only finitely many terms, append
zero terms. The series converges in projective norm, and its sums at
the ends of the blocks are the tensors $u_n$.

Lemma~\ref{lem:trace} now applies with $E=A$. More precisely, it gives
the compact set $K=\{0,b_1,b_2,\ldots\}$ and the positive constant
$\eta=(\sum_j\|\ell_j\|)^{-1}$. For every bounded finite-rank operator
$T\colon A\to A$, we obtain
\[
\sup_{a\in K}\|Ta-a\|\ge\eta.
\]
This proves Theorem~\ref{thm:main}.
\end{proof}

\end{document}